\documentclass[a4paper,12pt]{amsart}

\usepackage{cmap}
\usepackage[T2A]{fontenc}
\usepackage[main=english,russian]{babel}
\usepackage[utf8]{inputenc}

\usepackage{textcase}

\usepackage{hyperref}
\usepackage{setspace,amsmath,amssymb,amscd,amsthm,amsfonts}
\usepackage{afterpage}

\usepackage[left=2.5cm,right=2.5cm,top=2.5cm,bottom=2.5cm]{geometry}
\usepackage{xcolor}

\usepackage{import, xifthen, pdfpages, transparent}

\newtheorem{formula}{}[section]
\newtheorem{corollary}[formula]{Corollary}
\newtheorem{lemma}[formula]{Lemma}
\newtheorem{theorem}[formula]{Theorem}
\newtheorem{proposition}[formula]{Proposition}
\newtheorem*{problem}{Problem}
\theoremstyle{definition}

\newtheorem{example}[formula]{Example}

\theoremstyle{remark}
\newtheorem{remark}{Remark}

\DeclareMathOperator{\link}{link}

\DeclareMathOperator{\conv}{conv}
\DeclareMathOperator{\sk}{sk}

\DeclareMathOperator{\Perm}{Perm}
\DeclareMathOperator{\relint}{relint}

\newcommand{\K}{\mathcal K}
\renewcommand{\L}{\mathcal L}
\newcommand{\RR}{\mathbb R}
\newcommand{\CC}{\mathbb C}
\newcommand{\ZZ}{\mathbb Z}
\renewcommand{\le}{\leqslant}
\renewcommand{\ge}{\geqslant}

\newcommand{\R}{\mathcal R}

\begin{document}
\makeatletter
\def\@@and{и}
\makeatother

\title{The $K(\pi, 1)$ problem for complements of diagonal subspace arrangements}
\author{Vsevolod Tril}
\address{Steklov Mathematical Institute of Russian Academy of Sciences, Moscow, Russia;\newline
National Research University Higher School of Economics, Moscow, Russia.}
\email{\href{mailto:vtril@mi-ras.ru}{vtril@mi-ras.ru}}
\thanks{This work was supported by the Russian Science Foundation under grant no.~26-11-00052, https://rscf.ru/project/26-11-00052/}

\begin{abstract}
We study the $K(\pi, 1)$ problem for arrangements of diagonal subspaces.
We obtain a sufficient condition for the complement of a diagonal arrangement to be aspherical by constructing metrics of non-positive curvature on the permutohedral complex.
The fundamental group of the complement of a diagonal arrangement is calculated in terms of the pure twin group, and an example of a non-$K(\pi, 1)$ diagonal arrangement is constructed.
\end{abstract}

\maketitle

\section{Introduction}\label{s1}
It is well known that the complement of an arrangement of hyperplanes $\{ z_i = z_j\}$ in
$\CC^m$ is an Eilenberg--Mac~Lane space for the pure braid group.
This fact was proved in~\cite{FN62} using the theory of configuration spaces and was used in~\cite{Arn69} for calculating the cohomology ring of the pure braid group.

Later in~\cite{Br71},~\cite{Del72} the analogous statement was proved for any spherical Artin group.
Namely, for any finite Coxeter group the complement to the complexified arrangement of reflection hyperplanes is the Eilenberg--Mac~Lane space
for the corresponding pure Artin group.
These results motivated the study of the so-called \emph{$K(\pi, 1)$ problem}:

\begin{problem}\label{K(pi, 1)-problem}
Given an arrangement of codimension 2 subspaces in $\RR^m$,
is it true that the complement is a $K(\pi, 1)$ space?
\end{problem}

The following two classes of arrangements defined by a simplicial complex $\K$ are of particular interest.
The first class consists of coordinate subspace arrangements, which are well studied in toric topology.
Buchstaber and Panov proved in~\cite{BP00} that the complement $U_\RR(\K)$ of a coordinate arrangement is homotopy equivalent to a moment-angle complex.
This observation made it possible to calculate the cohomology ring of coordinate arrangement complements and, in some cases, to describe their homotopy type, see~\cite[\S4.7 and Chapter~8]{BP}.
Moment-angle complexes play an important role in many constructions of algebraic and symplectic geometry~\cite{P25}, and in combinatorics and data analysis~\cite{BLPSS}.

The second class consists of diagonal subspace arrangements introduced in~\cite{Bj92} (as hypergraph arrangements).
The work~\cite{BP00} established a connection between the complements $D_\RR(\K)$ of diagonal arrangements and loop spaces on polyhedral products; this link was further explored in~\cite{Dobr09}.

The permutohedral complex $\Perm(\K)$ was introduced in~\cite{PT} for studying diagonal arrangements and made it possible to calculate the product in the cohomology ring $H^*(D_\RR(\K))$ using the Saneblidze--Umble cellular diagonal approximation of the permutohedron~\cite{SU}.
The work~\cite{T25} investigates the connection between coordinate and diagonal arrangement complements.

Diagonal arrangements and the fundamental group of their complements naturally arise in the study of anyon physics~\cite{HK18},~\cite{HK20}.

A solution to the $K(\pi, 1)$ problem of coordinate arrangements follows from~\cite{PV16}.
It is proved there that the real moment-angle complex is aspherical if and only if it corresponds to a flag simplicial complex.
Moreover, in the flag case it is the classifying space of the commutator subgroup of a right-angled Coxeter group.

We study the $K(\pi, 1)$ problem for diagonal arrangements.
We consider the piecewise Euclidean metric on the permutohedral complex and its cubical subdivision and prove the following.

\begin{theorem}\label{npc-equiv}
The following conditions are equivalent:
\begin{itemize}
  \item[(a)] any two distinct maximal faces of $\K$ have at most one vertex in common;
  \item[(b)] the piecewise Euclidean metric on $\Perm(\K)$ has non-positive curvature;
  \item[(c)] the piecewise Euclidean metric on the cubical subdivision of $\Perm(\K)$ has non-positive curvature.
\end{itemize}
\end{theorem}

As a corollary we obtain a sufficient condition for the complement $D_\RR(\K)$ of a diagonal arrangement to be aspherical.
\begin{theorem}\label{asphericity}
Suppose that any two distinct maximal faces of $\K$ have at most one vertex in common.
Then any connected component of $D_\RR(\K)$ is a $K(\pi, 1)$-space.
\end{theorem}

The paper is organised as follows.
Section~\ref{s2} contains preliminary definitions and constructions.
In Section~\ref{s3} we describe the fundamental group of coordinate and diagonal arrangement complements and provide an example of a diagonal arrangement with non-aspherical complement, thereby exhibiting an error in~\cite[Corollary~4.4.3]{DJS}.
In Section~\ref{s4} we use the projection from the permutohedron to the cube to study the relationship between the fundamental groups of permutohedral and real moment-angle complexes.
In Section~\ref{s5} we recall the theory of $\mathrm{CAT}(0)$ spaces, and in Section~\ref{s6} we prove Theorems~\ref{npc-equiv}~and~\ref{asphericity}.

\subsection*{Acknowledgements} I wish to express my deep gratitude to my scientific advisor Taras Panov for stating the problem, fruitful discussions, help and support.
Also I would like to thank Alexander Gaifullin for helpful remarks on non-positively curved spaces and Andrei Vesnin for valuable advice on twin groups.

\section{Preliminaries}\label{s2}

An \textit{abstract simplicial complex} on a set $V$ is a collection $\K$ of subsets $\sigma \subset V$ called \emph{simplices},
that satisfies the condition: if $\sigma \in \K$ and $\tau \subset \sigma$, then $\tau \in \K$.
Usually $V$ is the set $[m] = \{1, 2, \ldots, m \}$.

Singleton subsets $\{v\} \in \K$ are called \textit{vertices} of $\K$.
If all subsets $\{v\} \subset V$ are vertices of $\K$, then $\K$ is a simplicial complex on the \emph{vertex set} $V$.
Subsets $\{ v \} \notin \K$ are called \emph{ghost vertices}.

A \textit{missing face} of $\K$ is a subset $I \subset V$ such that $I \notin \K$,
and any proper subset of $I$ is a simplex of $\K$.
The set of missing faces of $\K$ is denoted by $MF(\K)$.

A simplicial complex is \emph{flag} if any set of its pairwise adjacent vertices spans a simplex.
Equivalently, a simplicial complex is flag if any of its missing face $I$ satisfies $|I| \le 2$, i.e. it is a ghost vertex or a missing edge.

Any subset $I \subset V$ defines a \emph{link} and a \emph{full subcomplex} of $\K$:
$$
\link_\K I = \{J \in \K : I \sqcup J \in \K \}, \quad \K_I = \{J \in \K : J \subset I \}.
$$
This combinatorial definition of a link has a geometric meaning described in Section~\ref{s5}.

An {\it arrangement} is a finite set $\mathcal{A} = \{L_1, \ldots, L_r \}$ of subspaces of some affine space (either real or complex).

An arrangement $\mathcal{A} = \{L_1, \ldots, L_r \}$ is called \emph{coordinate},
if each subspace $L_i$, $i = 1, \ldots, r$, is a coordinate subspace.
Any coordinate subspace in $\RR^m$ has the form
$$C_I = \{(x_1, \ldots, x_m) \in \RR^m : x_{i_1} = \ldots = x_{i_k} = 0 \}, $$
where $I = \{i_1, \ldots, i_k \}$ is a subset of $[m]$.

For each simplicial complex $\K$ on $[m]$ we define a 
\emph{real coordinate arrangement}
$\mathcal{CA}(\K)$ by
$$\mathcal{CA}(\K) = \{C_I \colon I \notin \K \}.$$
The complement of this arrangement is denoted by $U_{\RR}(\K)$,
that is
$$U_{\RR}(\K) = \RR^m \backslash \bigcup_{I \notin \K} C_I.$$

\begin{proposition}[\cite{BP00}, Proposition~5.2.2]
The assignment $\K \mapsto U_\RR(\K)$ defines a one-to-one order preserving correspondence between the set of simplicial complexes on $[m]$ and the set of coordinate arrangement complements in~$\RR^m$.
\end{proposition}

The following CW complex called a \emph{real moment-angle complex} is useful for studying coordinate arrangement complements.
It is defined by a simplicial complex $\K$ on $[m]$
as the union of products
$$
\R_\K = \bigcup_{J \in \K} \prod_{i \in J} D^1 \times \prod_{i \notin J} S^0,
$$
taken in the cube $I^m = (D^1)^m = [-1, 1]^m$.
Here $S^0 = \partial D^1 = \{-1, 1 \} \subset D^1$ is a 0-dimensional sphere.

\begin{theorem}[\cite{BP00}, Theorem~5.2.5]\label{coord-moment}
There is a deformation retraction
$$U_\RR(\K) \stackrel{\simeq}\longrightarrow \R_\K.$$
\end{theorem}

Cohomology groups of $U_\RR(\K) \simeq \R_\K$ can be calculated via cohomology of full subcomplexes in $\K$ using the \emph{Hochster decomposition} from the following theorem.

\begin{theorem}[see~\cite{BP}, Corollary~8.3.6]
There are isomorphisms
\begin{equation}\label{Hoch}
H_q(\R_\K) \cong \bigoplus_{I \subset [m]} \widetilde{H}_{q-1}(\K_I),\quad
H^q(\R_\K) \cong \bigoplus_{I \subset [m]} \widetilde{H}^{q-1}(\K_I).
\end{equation}
\end{theorem}

For each subset $I = \{ i_1, \ldots, i_k\} \subset [m]$ define a \textit{diagonal subspace} $D_I \subset \RR^m$ by
$$D_I = \{(x_1, \ldots, x_m) \in \RR^m \colon x_{i_1} = \ldots = x_{i_k} \}. $$
An arrangement $\mathcal{A} = \{L_1, \ldots, L_r \}$ is called \emph{diagonal}, if all its subspaces $L_i$, $i = 1, \ldots, r$, are diagonal subspaces.

Given a simplicial complex $\K$ on $[m]$ without ghost vertices, the \textit{real diagonal arrangement} $\mathcal{DA}(\K)$ is the set of subspaces $D_I$ such that $I$ is not a simplex of $\K$:
$$\mathcal{DA}(\K) = \{D_I \colon I \notin \K \}.$$
We denote the complement of this arrangement by $D_{\RR}(\K)$, that is
$$D_{\RR}(\K) = \RR^m \backslash \bigcup_{I \notin \K} D_I.$$

\begin{proposition}[\cite{BP00}, Proposition~5.3.2]
The assignment $\K \mapsto D_\RR(\K)$ defines a one-to-one order preserving correspondence between the set of simplicial complexes on the vertex set $[m]$ and the set of diagonal subspace arrangement complements in $\RR^m$.
\end{proposition}

As shown in~\cite{T25}, coordinate and diagonal arrangements are closely related to each other.
In particular, cohomology groups of some diagonal arrangement complements admit a Hochster decomposition similar to coordinate arrangements.
\begin{proposition}\label{Hochster}
Suppose that every pair of missing faces of $\K$ have a common vertex.
Then there are isomorphisms
$$
\widetilde{H}_q(D_\RR(\K)) \cong \bigoplus_{I \subset [m]} \widetilde{H}_q(\K_I), \quad
\widetilde{H}^q(D_\RR(\K)) \cong \bigoplus_{I \subset [m]} \widetilde{H}^q(\K_I).
$$
\end{proposition}
\begin{proof}
The statement follows from the connection between coordinate and diagonal arrangement complements~\cite[Theorem~1]{T25}, the suspension isomorphism and formula~\eqref{Hoch}.
See also~\cite[Proposition~5]{T25}, where the same decomposition is obtained from the Goresky--MacPherson formula in the complex case.
\end{proof}

Let us give another result of~\cite{T25} that will be needed in what follows.
\begin{proposition}[\cite{T25}, Proposition~6]\label{diag-coord}
Suppose that a simplicial complex $\mathcal{K}$ on the vertex set $[m]$ contains a face on $m-1$ vertices.
Denote the remaining vertex by $v$.
Then there is a homotopy equivalence
$$
D_\RR(\K) \simeq U_\RR(\link_\K v).
$$
\end{proposition}
\begin{example}\label{torus}
Consider a simplicial complex $\K$ with missing faces $\{1, 2, 3\}$ and $\{3, 4, 5\}$.
Then $D_\RR(\K) \simeq U_\RR(\link_\K \{3\}) \simeq \R_{\link_\K \{3\}}$.
Note that $\link_\K \{3\}$ is the boundary of a square, so $\R_{\link_\K \{3\}} \cong T^2$.
Thus, $D_\RR(\K)$ is homotopy equivalent to the torus $T^2$.
\end{example}

We use the permutohedral complex introduced in~\cite{PT} for studying diagonal arrangements.
Recall that the \emph{permutohedron} is a polytope in $\RR^m$ given by
\[
\Perm^{m-1} = \conv\{\left({ \sigma(1), \ldots, \sigma(m) } \right) \in \RR^m \colon \sigma \in S_m \}.
\]
Its face poset is described as follows.

\begin{theorem}[see~\cite{BP}, Proposition~1.5.5]\label{Perm-face}
The faces of $\Perm^{m-1}$ of dimension $p$ are in one-to-one correspondence between the ordered partitions of
$[m]$ into $m - p$ nonempty parts.
An inclusion of faces $G \subset F$ holds if and only if the ordered partition corresponding to $G$ can be obtained by refining the ordered partition corresponding to $F$.
\end{theorem}
An ordered partition of $[m]$ into non-empty subsets $U_1, \ldots, U_p$ is denoted by $(U_1 | \cdots | U_p)$. 
We denote by $F(U_1 | \cdots | U_p )$ the corresponding face of $\Perm^{m-1}$.
We also assume that the elements of each subset are listed in increasing order.

\begin{figure}
\centering
\includegraphics[width=0.5\linewidth]{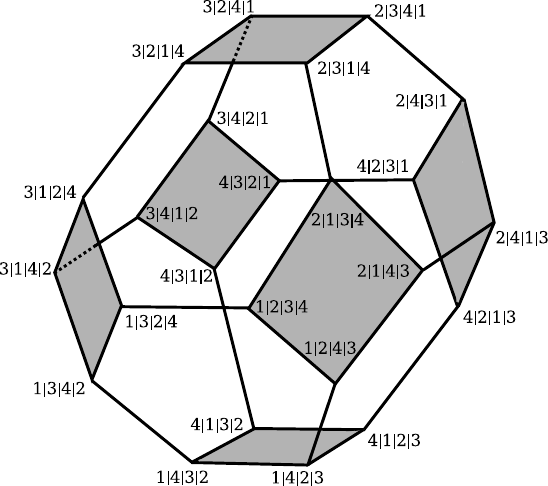}
\caption{Complex $\Perm(\K)$ for the complete graph on four vertices}
\label{perm-fig}
\end{figure}

For each simplicial complex $\K$ on the vertex set $[m]$ we define the \emph{permutohedral complex} $\Perm(\K)$
as the following subcomplex in $\Perm^{m-1}$:
\[
\Perm(\K) = \bigcup_{\substack{U_1, \ldots, U_p \in \K, \\ U_1 \sqcup \cdots \sqcup U_p = [m]}} F(U_1 | \cdots | U_p).
\]
See Fig.~\ref{perm-fig} for the case when $\K$ is the full graph on 4 vertices.
\begin{theorem}[\cite{PT}, Theorem~4.6]\label{perm-k}
There is a deformation retraction
$$D_{\RR}(\K) \stackrel{\simeq}\longrightarrow \Perm(\K).$$
\end{theorem}

\section{Fundamental group}\label{s3}

\subsection{Coordinate arrangements}\label{comm_Coxeter}
Recall that a \emph{right-angled Coxeter group} corresponding to a simplicial complex $\K$ is the group
$$
RC_\K = F(g_1, \ldots, g_m) / (g_i^2 = 1, g_i g_j = g_j g_i \text{ for } \{i, j \} \in \K\}),
$$
where $F(g_1, \ldots, g_m)$ is the free group generated by $g_1, \ldots, g_m$.

The following result of~\cite{PV16} together with Theorem~\ref{coord-moment} gives a full solution to the $K(\pi, 1)$ problem for coordinate arrangements.

\begin{theorem}[\cite{PV16}, Corollary~3.4]
Let $\K$ be a simplicial complex on $m$ vertices and $\R_\K$ be the corresponding real moment-angle complex.
Then
\begin{itemize}
\item[(a)] $\R_\K$ is aspherical if and only if $\K$ is flag;
\item[(b)] $\pi_1(\R_\K)$ is isomorphic to the commutator subgroup $RC'_\K$.
\end{itemize}
\end{theorem}

A presentation of $\pi_1(\R_\K) \cong RC'_\K$ was studied in~\cite{PV16}, \cite{Vyl}.
In the work~\cite{PV16} a minimal set of generators given by iterated commutators was described by analogy with the homology algebras of the loop spaces on moment-angle complexes.
In the same way in~\cite{PV19} a minimal set of generators of a right-angled Artin group was described.
The work~\cite{Vyl} provided another minimal set of generators and an algorithm for calculating relations between them.

We use the generators given in~\cite{Vyl}.
For each $J \subset [m]$, $i \in J$ consider the following element of $RC_\K$:
\begin{equation}\label{Fedya}
L(i, J) = \prod_{j \in J} g_j \cdot g_i^{-1} \cdot
\Big({ \prod_{j \in J \setminus \{i\}} g_j }\Big)^{-1} \in RC_\K,
\end{equation}
where the products over $J$ and $J\setminus \{i\}$ are in ascending order.

\begin{theorem}[see~\cite{Vyl}, Theorem~4.11]
The group $\pi_1(\R_\K) \cong RC'_\K$ is generated by $L(i, J)$, $i \in J \subset[m]$.
\end{theorem}

These generators admit the following geometric interpretation.
Choose a basepoint $x_0 = (-1, -1, \ldots, -1) \in \R_\K$.
To each generator $g_i \in RC_\K$ we assign an edge orthogonal to the hyperplane $\{x_i = 0\}$.
Then a product of generators corresponds to an edge path in the real moment-angle complex.
The CW structure of the moment-angle complex implies that any homotopy between two edge paths can be realised by a relation in the Coxeter group $RC_\K$. Therefore, $RC_\K$ is isomorphic to the group of homotopy classes of edge paths from $x_0$ in $\R_\K$ with the concatenation product. Under this correspondence, the generators~\eqref{Fedya} map into edge loops with the basepoint~$x_0$.

\subsection{Diagonal arrangements}
If a simplicial complex $\K$ has a missing edge $\{i, j \}$, 
then the corresponding diagonal arrangement contains a hyperplane $\{x_i = x_j \}$, so its complement is disconnected.
Hence, the fundamental group of $D_\RR(\K)$ is well defined if and only if $\K$ is 1-neighbourly, that is, $\K \supset\sk^1 \Delta^{m-1}$.

First, consider the case when there are no faces of dimension $\ge 2$,
i.e. $\K = \varGamma_m = \sk^1 \Delta^{m-1}$.
Then $\mathcal{DA}(\varGamma_m)$ consists of all subspaces $\{x_i = x_j = x_k \}$, $i \neq j \neq k \neq i$, and is called the \emph{3-equal arrangement}.
The fundamental group of the complement $D_\RR(\varGamma_m)$ was described in~\cite{Kh96},~\cite{BSV} using twin groups.

The \emph{twin group} $T_m$ is a right-angled Coxeter group of the form
\begin{equation}\label{twin-group}
	T_m = F(s_1, \ldots, s_{m-1}) / (s_i^2 = 1, s_i s_j = s_j s_i, \text{ if } |i - j| \ge 2).
\end{equation}

This group has a geometric interpretation similar to the braid group.
Namely, consider the set of configurations of $m$ arcs in a strip $\RR \times [0, 1] \subset \RR^2$ connecting $m$ marked points on the lines $y = 0$ and $y = 1$ satisfying the conditions:
\begin{itemize}
	\item[$\bullet$] each arc is monotone in $y \in [0, 1]$,
	\item[$\bullet$] no three arcs have a point in common.
\end{itemize}
Two such configurations are equivalent if one can be deformed into the other by a homotopy of arcs that fixes the endpoints.
An equivalence class of a configuration is called a \emph{twin}.

\begin{figure}
	\centering
	\includegraphics[width=0.45\linewidth]{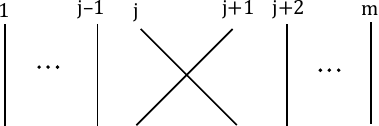}
	\caption{A generator $s_j$.}
	\label{twins}
\end{figure}

The product of two twins is defined by placing one on top of the other, as in the case of braids.
A generator $s_j$ corresponds to a configuration of arcs shown in Fig.~\ref{twins}.

The endpoints of a twin define a permutation of the set $\{1, \ldots, m\}$.
Hence, there is an epimorphism $\Phi \colon T_m \to S_m$ given by
$\Phi(s_i) = (i,\, i+1)$.
The kernel of this epimorphism is called the \emph{pure twin group} and is denoted by $PT_m$.

\begin{theorem}[see~\cite{Kh96}, Proposition~3.2]\label{pure-twins}
Let $\K=\varGamma_m$ be the full graph with $m$ vertices.
Then
$
D_\RR(\varGamma_m)$ is a $K(PT_m, 1)$-space.
\end{theorem}

\begin{figure}
	\centering
	\includegraphics[width=0.7\linewidth]{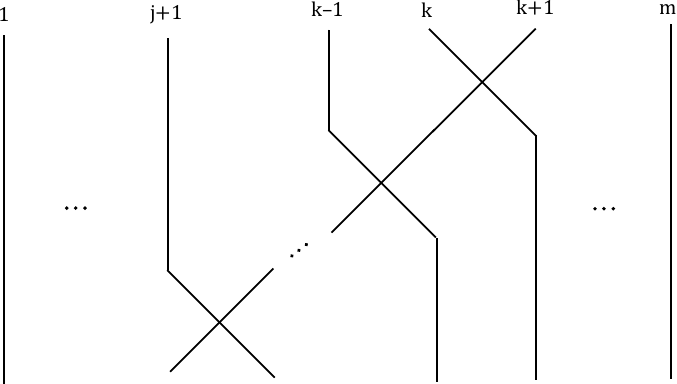}
	\caption{An element $p_{k,j}$.}
	\label{p_kj}
\end{figure}

The structure of the pure twin group was described in~\cite{BSV}.
We use the notation
\begin{gather*}
a^b := b^{-1} a b, \\
p_{k, j} := s_k s_{k-1} \cdots s_{j+1}, \quad j < k,\\
p_{k, k} := 1, \quad j = k,\\
\Lambda_m := \{p_{1, i_1} p_{2, i_2} \cdots p_{m-1, i_{m-1}} \colon 0 \le i_k \le k, \text{ } k = 1, 2, \ldots, m-1\}.
\end{gather*}
Note that $\Lambda_m$ is a Schreier set for the subgroup $PT_m$ of $T_m$, that is, its elements are coset representatives of $T_m / PT_m = S_m$.
The elements $p_{k, j}$ are mapped by $\Phi$ to the cycle permutation $\sigma = (j+1,\, j+2,\, \ldots,\, k+1)$.
Geometrically, they move the $(k+1)$th thread to the $(j+1)$th place, see Fig.~\ref{p_kj}.

\begin{theorem}[\cite{BSV}, Theorem~4]
The pure twin group $PT_m$ is generated by $PT_{m-1}$ together with the following additional generators
\begin{equation}\label{generators}
\left\{ {
	\big( (s_{l-1} s_l)^3 \big)^{(\lambda_0 p_{m-1, l})^{-1}} \colon 2 \le l \le m-1 \text{ and } \lambda_0 \in \Lambda_{m-1}
} \right\}
\end{equation}
\end{theorem}

By analogy with Section~\ref{comm_Coxeter} we give an interpretation of these constructions in terms of the permutohedral complex.
Note that elements of $F(s_1, \ldots, s_{m-1})$ define edge paths in $\Perm(\varGamma_m)$. Namely, multiplying a word $S$ by $s_i$ from the right results in adding the edge $F(\sigma(1) | \ldots | \sigma(i), \, \sigma(i+1)| \ldots|\sigma(m))$ to the path corresponding to $S$, where
$\sigma = \Phi(S)$.
The commutation relations~\eqref{twin-group} arise from 2-dimensional faces of the form
$$
F(\sigma(1)| \ldots | \sigma(i), \, \sigma(i+1) | \ldots | \sigma(j), \, \sigma(j+1) | \ldots|m), \quad j - i \ge 2.
$$

Therefore, an element of the twin group $T_m$ defines uniquely an edge path from $v_0 = F(1|2|\ldots|m)$ in $\Perm(\varGamma_m)$, and the product of twins corresponds to the path concatenation.
Pure twins define edge loops with basepoint $v_0$.
It is easy to check that the generators~\eqref{generators} correspond to the paths along the boundaries of the hexagons
$$
F(\sigma(1) | \cdots | \sigma(l-1), \, \sigma(l), \, m | \sigma(l+1) | \cdots | \sigma(m-1)),
$$
where $\sigma = \Phi(\lambda_0) \in S_{m-1}$. This implies that 
a homotopy between two edge paths in $\Perm(\varGamma_m)$ is realised by
a relation in the twin group $T_m$.

Now we can describe the group $\pi_1(D_\RR(\K))$ for any 1-neighbourly $\K$.
By Theorem~\ref{perm-k} we have $\pi_1(D_\RR(\K)) = \pi_1(\Perm(\K))$.
The complex $\Perm(\K)$ is obtained from $\Perm(\varGamma_m)$ by adding new faces of dimension~$\ge 2$. These new faces produce new homotopies between edge paths, and therefore add new relations to $\pi_1(\Perm(\varGamma_m))=PT_m$. These new relations are described next:


\begin{theorem}\label{pi_1-quotient}
Let $\K$ be a 1-neighbourly simplicial complex on $m$ vertices, and let $v_0 = F(1|2|\ldots|m) = (1, 2, \ldots, m) \in \RR^m$.
Then $\pi_1(D_\RR(\K), v_0)$ is the quotient of $PT_m$ by the normal closure of the set
\begin{multline*}
	\Big\{
	\big( (s_{l-1} s_l)^3 \big)^{\lambda^{-1}} \bigr|\text{ } 2 \le l \le m-1, \text{ } \lambda \in \Lambda_{m}, \text{ }
	\{\Phi(\lambda)(l-1),\, \Phi(\lambda)(l),\, \Phi(\lambda)(l+1) \} \in \K
	\Big\}.
\end{multline*}
\end{theorem}
\begin{proof}
By Theorem~\ref{perm-k} we have $\pi_1(D_\RR(\K), v_0) = \pi_1(\Perm(\K), v_0)$.
Note that the 2-skeleton of $\Perm(\K)$ can be obtained from the 2-skeleton of $\Perm(\varGamma_m)$ by adding hexagonal faces of the form
$$
F(\sigma(1) | \ldots | \sigma(l-1), \, \sigma(l), \, \sigma(l+1)| \ldots | \sigma(m)),
$$
where $\{\sigma(l-1),\sigma(l), \sigma(l+1) \} \in \K$.
Thus, the van~Kampen theorem implies that $\pi_1(\Perm(\K), v_0)$ is the quotient of $PT_m$ by the normal closure of the set
$$
\lambda (s_{l-1} s_l)^3 \lambda^{-1},
$$
for $\lambda \in \Lambda_m$ such that $\Phi(\lambda) = \sigma$.
\end{proof}

\begin{corollary}\label{pi_1-generators}
The group $\pi_1(D_\RR(\K), v_0)$ is generated by
\begin{multline}\label{all-generators}
\Big\{
	\big( (s_{l-1} s_l)^3 \big)^{(\lambda_0 p_{n-1, l})^{-1}} \bigr| 2 \le l \le n-1 \le m, \text{ } \lambda_0 \in \Lambda_{n-1}, \\
	\{\Phi(\lambda_0 p_{n-1, l})(l-1),\, \Phi(\lambda_0 p_{n-1, l})(l),\, n \} \notin \K
\Big\}
\end{multline}
\end{corollary}
\begin{proof}
By the preceding theorem, the loops in~\eqref{generators} for which
$$\{\Phi(\lambda_0 p_{n-1, l})(l-1),\, \Phi(\lambda_0 p_{n-1, l})(l),\, n \} \in \K,$$
are null-homotopic.
\end{proof}

\subsection{An example of a non-aspherical diagonal arrangement complement}\label{non-K(pi,1)}
\begin{example}\label{nadac}
Consider the diagonal arrangement in $\RR^6$ consisting of three subspaces
$$
\{ x_1 = x_2 = x_3\}, \quad \{x_3 = x_4 = x_5 \}, \quad \{x_1 = x_5 = x_6 \}.
$$
This arrangement corresponds to the simplicial complex $\K$ with pairwise intersecting missing faces $\{ 1, 2, 3\}$, $\{ 3, 4, 5 \}$, $\{1, 5, 6 \}$.
By Proposition~\ref{Hochster} we can calculate homology of $D_\RR(\K)$ via homology of full subcomplexes:
\begin{gather*}
  H_0(D_\RR(\K)) = \ZZ, \quad H_1(D_\RR(\K)) = \ZZ^3, \quad H_2(D_\RR(\K)) = \ZZ^4,\\
  H_q(D_\RR(\K)) = 0 \text{ if } q \ge 3.
\end{gather*}  

Now we compute the fundamental group of the complement.
We claim that $\pi_1(D_\RR(\K)) = \ZZ^3$.
Informally speaking, the generators are the three unit circles in the orthogonal planes to the subspaces of the arrangement.
The homotopy classes of the corresponding loops are independent of the position of the circles, since pairwise intersections of subspaces have codimension~2 in each of them.
The commutation relation can be reduced to the torus calculation in Example~\ref{torus}.

However, one should be careful when working with the fundamental group of the complement of a \emph{real} arrangement, since it is not determined by the combinatorics of an arrangement~\cite{Zieg93}.
We compute the fundamental group using the presentation of Corollary~\ref{pi_1-generators}, which extends the result of~\cite{BSV}.

By Corollary~\ref{pi_1-generators} the fundamental group of $\Perm(\K)$ is generated by the loops~\eqref{all-generators} along the boundaries of three types of hexagons:
\begin{itemize}
\item[I.] Hexagons in $\Perm^5$ corresponding to partitions with the set $\{1, 2, 3\}$.
\item[II.] Hexagons in $\Perm^5$ corresponding to partitions with the set $\{3, 4, 5\}$.
\item[III.] Hexagons in $\Perm^5$ corresponding to partitions with the set $\{1, 5, 6\}$.
\end{itemize}

We claim that the loops of each type are homotopic to powers of the loops $a = (s_1 s_2)^3$, $b = (s_3 s_4)^3$, $c = p_{4,1} p_{5,2} (s_1 s_2)^3 (p_{4,1} p_{5,2})^{-1}$, respectively.

Generators~\eqref{all-generators} of type~I have constant threads 4, 5, 6.
Hence, all of them are contained in the subcomplex $\Perm(\K) \cap F(123|4|5|6)$ and therefore are homotopic to powers of $a$.

Similarly, generators of type~II lie in the subcomplex $\Perm(\K) \cap F([5]|6) = \Perm(\K_{[5]})$.
Example~\ref{torus} implies $\Perm(\K_{[5]}) \simeq T^2$.
In this subcomplex, loops are homotopic if and only if they represent homologous cycles.
We see that generators of type~II are homologous (and homotopic) to powers of the class $b$.

For generators of type~III an explicit homotopy is presented in Appendix~A.

It follows that the group $\pi_1(\Perm(\K), v_0)$ is generated by the homotopy classes of $a, b, c$.
The elements $[a], [b] \in \pi_1(\Perm(\K), v_0)$ commute since they are contained in $\Perm(\K_{[5]})$.

For $[a]$ and $[c]$, we choose their representatives
$$s_1 s_2 s_3 s_2 s_1 (s_2 s_3)^3 s_1 s_2 s_3 s_2 s_1 \quad \text{and} \quad
s_1 s_2 s_3 s_2 s_1 (s_4 s_5)^3 s_1 s_2 s_3 s_2 s_1,$$
which define loops along the boundaries of $F(4|123|5|6)$ and $F(4|2|3|156)$ respectively. These loops lie in the subcomplex $\Perm(\K) \cap F(4|\{1,2,3,5,6\}) = \Perm(\K_{[6] \backslash \{4\}}) \simeq T^2$ (see Example~\ref{torus}), and therefore $[a]$ and $[c]$ commute.

Similarly, for $[b]$ and $[c]$ we choose representatives
$$
s_1 s_2 s_3 s_4 s_5 (s_2 s_3)^3 s_5 s_4 s_3 s_2 s_1 \quad \text{ and } \quad
s_1 s_2 s_3 s_4 s_5 (s_4 s_5)^3 s_5 s_4 s_3 s_2 s_1,
$$
which define loops along the boundaries of $F(2|345|6|1)$ and $F(2|3|4|156)$ respectively. They lie in $\Perm(\K_{[6] \backslash \{2\}}) \simeq T^2$, and therefore $[b]$ and $[c]$ commute.

Thus, the group $\pi_1(\Perm(\K), v_0)$ is abelian and hence is isomorphic to $H_1(\Perm(\K)) = \ZZ^3$.
However, homology of $\Perm(\K) \simeq D_\RR(\K)$ differs from that of $T^3 = K(\ZZ^3, 1)$, which implies that $D_\RR(\K)$ is not aspherical.
\end{example}

\begin{remark}
A sufficient condition for the complement of a codimension~2 arrangement to be a $K(\pi, 1)$-space is suggested in~\cite[Corollary~4.4.3]{DJS} (see also the reformulation~\cite[Corollary~6.3]{Kim08} for the case of diagonal arrangements).
However, the proof of this fact is based on the wrong statement \cite[Lemma~3.3.10]{DJS}, for which an immediate counterexample is provided by the simplex $L = \Delta^2$ with the set $\mathcal{T}$ consisting only of the 2-dimensional face.

We use our example of a non-aspherical diagonal arrangement to construct a counterexample to \cite[Corollary~4.4.3]{DJS}. Let $\K$ be the simplicial complex from Example~\ref{nadac}.
Let $\mathcal{S}$ be the simplicial complex obtained by adding to $\K$ a new vertex $\{7\}$ and six edges from $\{7\}$ to the vertices of~$\K$.

Consider the simplicial arrangement consisting of all diagonal hyperplanes $\{x_i = x_j \}$ in $\RR^7$. It splits $\RR^7$ into cones defined by the inequalities
$$
x_{\sigma(1)} > x_{\sigma(2)} > \cdots > x_{\sigma(7)}
$$
for $\sigma \in S_7$.
The boundary of each cone intersects the arrangement~$\mathcal{DA}(\mathcal{S})$ at a codimension~2 subcomplex, since all subspaces of the form $\{x_i = x_j = x_7 \}$ belong to~$\mathcal{DA}(\mathcal{S})$.
Hence, the arrangement~$\mathcal{DA}(\mathcal{S})$ satisfies the conditions of \cite[Corollary~4.4.3]{DJS}.

However, the permutohedral complex $\Perm(\mathcal{S}) \simeq D_\RR(\mathcal{S})$ has a non-aspherical retract $\Perm(\K) = \Perm(\mathcal{S}_{[6]})$.
The retraction is defined by the piecewise linear formula
$$
  F(U_1 | \ldots |U_p) \mapsto F(U_1 \cap [6] | \ldots | U_p \cap [6] | 7),
$$
where all empty entries are removed.

Thus, the arrangement $\mathcal{DA}(\mathcal{S})$ has non-aspherical complement, in contradiction to \cite[Corollary~4.4.3]{DJS}.
\end{remark}

\section{The projection from the permutohedron to the cube}\label{s4}

We establish the connection between the fundamental groups of coordinate and diagonal arrangement complements using the piecewise linear projection $\rho \colon \Perm^{m-1} \to I^{m-1}$ constructed in~\cite{SU}.
On each face of the permutohedron it is given by
\begin{equation}\label{rho-face}
	\rho \left({F(U_1 | \ldots | U_p) }\right) = \prod_{i \in \sigma}D^1 \times \prod_{i \in \tau} \{ 1 \} \times \prod_{i \notin \sigma \cup \tau} \{-1\},
\end{equation}
where  $\sigma = \{i \mid \exists j : \{i, i+1 \} \subset U_j \}$,
$\tau = \{i \mid \exists j < k:  i + 1 \in U_j, \text{ } i \subset U_k\}.$

\begin{theorem}[\cite{PT}, Theorem~7.6] Let $\K$ be a simplicial complex on the vertex set $[m]$.
Then the image of $\Perm(\K)$ under the projection $\rho \colon \Perm^{m-1} \to I^{m-1}$ is a real moment-angle complex $\R_\mathcal{L}$ for some simplicial complex $\mathcal{L} = \mathcal{L}(\K)$ on the set $[m-1]$.
\end{theorem}

The work~\cite{PT} provides the following description of $\mathcal{L}(\K)$.
A set $J \subset [m-1]$ belongs to $\mathcal{L}(\K)$ if and only if each subset formed by consecutive elements $\{j, j+1, \ldots, j+k \}$ of $J$ together with the element $\{j + k + 1 \}$ spans a simplex of $\K$.

\begin{example}
\begin{figure}
\centering
\includegraphics[width=0.75\linewidth]{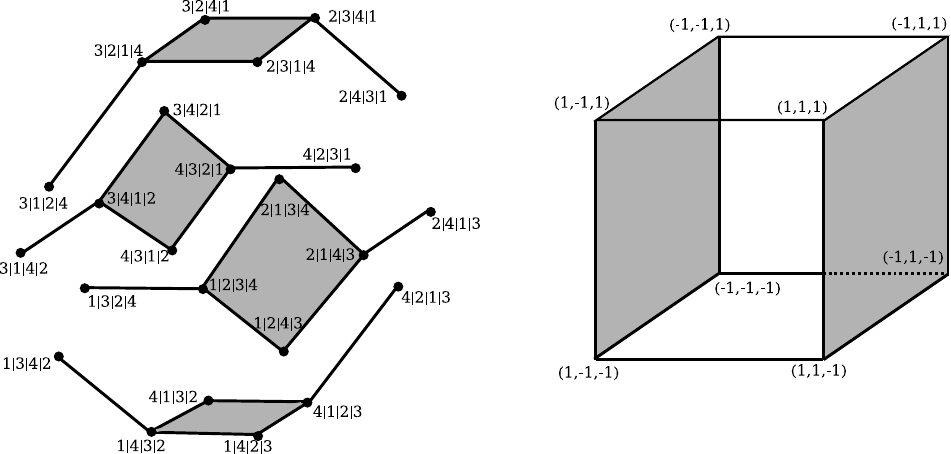}
\caption{Permutohedral complex $\Perm(\K)$ and real moment-angle complex $\R_{\L(\K)}$}
\label{perm-1234}
\end{figure}
Let $\K$=\begin{picture}(37, 20)
	\multiput(10, 2)(15, 0){2}{\line(0, 1){15}}%
	\multiput(10, 2)(0, 15){2}{\line(1, 0){15}}%
	\put(10, 2){\circle*{3}} \put(25, 2){\circle*{3}} \put(10, 17){\circle*{3}} \put(25, 17){\circle*{3}}%
	\put(2, 0){4} \put(30, 0){3} \put(2, 13){1} \put(30, 13){2}
\end{picture} be the boundary of a quadrilateral.
The corresponding permutohedral complex $\Perm(\K)$ and its image $\R_{\mathcal L(\K)}$ under the projection $\rho$ are shown in Fig.~\ref{perm-1234}.
\end{example}

Now we describe missing faces of $\mathcal{L}(\K)$.
\begin{proposition}\label{MF_L}
Let $\mathcal{L} = \L(\K)$ be the simplicial complex corresponding to the image of $\Perm(\K)$ under the projection $\rho$.
A set $I \subset [m-1]$ is a missing face of $\L$ if and only if the following holds:

\begin{enumerate}

\item $I = \{i, i+1, \ldots, i+k\}$,

\item $I \cup \{i+k+1 \} \notin \K$,

\item $I \in \K$,

\item $(I \cup \{i+k+1\}) \backslash\{i\} \in \K$.
\end{enumerate}
\end{proposition}
\begin{proof}
Let $I \subset [m-1]$ be a missing face.
Then there is a subset of consecutive indices 
$\{i, i+1, \ldots, i+k \} \subset I$ such that $\{i, i+1, \ldots, i+k+1 \} \notin \K$.
This implies $\{i, i+1, \ldots, i+k\} \notin \L$.
Since each proper subset of $I$ is a simplex of $\L$, we have $\{i, i+1, \ldots, i+k\} = I$.

If $k = 0$, conditions (1)--(4) hold (a diagonal arrangement is defined only for $\K$ without ghost vertices).
If $k > 0$, then $\{i, i+1, \ldots, i+k-1\}$ is a proper subset of $I$, so $\{i, i+1 \ldots i+k-1\} \in \L$, and $I = \{i, i+1, \ldots, i+k \} \in \K$.
Similarly,
$\{i+1, \ldots, i+k\} \in \L$ and $I \cup \{i+k+1\} \backslash \{i\} \in \K$.

Now suppose that conditions (1)--(4) hold.
Then $I \notin \L$.
Consider a proper subset $J \subset I$.
For each subset of consecutive indices $\{j, j+1, \ldots, j+l \} \subset J$ we have either $\{j, j+1, \ldots, j+l+1 \} \subset I \in \K$ (if $j+l \neq i+k$) or $\{j, j+1, \ldots, j+l+1 \} \subset (I \cup \{i+k+1\}) \backslash \{i\} \in \K$ (if $j \neq i$).
Thus, $J \in \L$ and $I \in MF(\L)$.
\end{proof}

We denote by $\K_\sigma$ the simplicial complex that is obtained from $\K$ by a permutation of vertices $\sigma \in S_m$.
We see that
\begin{equation}\label{K_sigma}
\K_\sigma = \{\sigma(I)\colon  I \in \K \} = \{I \subset [m]\colon \sigma^{-1}(I) \in \K \}.
\end{equation}
The collection of simplicial complexes $\L(\K_\sigma)$, $\sigma \in S_m$,
will be used in Section~\ref{s6} to estimate the curvature of $\Perm(\K)$.

The following theorem links the fundamental groups of coordinate and diagonal arrangement complements.
\begin{theorem}\label{epi}
The projection $\rho \colon \Perm^{m-1} \to I^{m-1}$ induces an epimorphism
$$\rho_* \colon \pi_1(\Perm(\K), v_0) \to \pi_1(\R_\L, x_0),$$
where $v_0 = F(1|2|\ldots|m)$, $x_0 = (-1, -1, \ldots, -1)$ and $\L = \L(\K)$.
\end{theorem}
\begin{proof}
We show that each generator $L(i, J)$~\eqref{Fedya} of $RC'_\L = \pi_1(\R_\L, x_0)$ has a preimage in $\pi_1(\Perm(\K), v_0)$.

First, we consider the case $J = \{l, l+1, \ldots, l+k \}$.
As noted above, $\Phi$ maps $p_{a, b}$ to the cycle $(b+1, b+2, \ldots, a+1)$.
It corresponds to the path in the permutohedral complex with vertices
$$
F(1|2|\cdots|b|b+1|\cdots|c|a+1|c+1|c+2|\cdots|a|a+2|a+3|\cdots|m), \quad c = a, \, a-1, \ldots, b-1.
$$
It follows that the edge path from $v_0$ defined by the product
$$
P_J = p_{l, l-1} p_{l+1, l-1} \cdots p_{l+k, l-1},
$$
is projected onto $\prod_{j \in J} g_j$.
The endpoint of the path is
\begin{equation}\label{q_1}
F(1|2|\cdots|l-1|l+k+1|l+k|\cdots|l+1|l|l+k+2|l+k+3|\cdots|m).
\end{equation}
Then we go from this vertex along the edge according to the multiplication by $s_{2l + k- i}$.
This path corresponds to the transposition of elements $i+1$ and $i$ in the partition~\eqref{q_1}.
It remains to check that
$$
p_{l+k, l-1}^{-1} p_{l+k-1, l-1}^{-1} \cdots p_{i+1, l-1}^{-1} p_{i, l}^{-1} p_{i-1, l-1}^{-1} \cdots p_{l, l-1}^{-1}
$$
is mapped to $\prod_{j \in J\backslash\{i\}}g_j$.
This immediately follows from the properties of $p_{k, j}$.

In the general case, we have $J = J_1 \sqcup \cdots \sqcup J_N$, where $J_t$ are maximal subsets of consecutive numbers in $J$, $i \in J_{n(i)} = \{l, l+1, \ldots, l+k \}$. 
Then a loop $L(i, J) \in \pi_1(\R_\L, x_0)$ has the preimage
$$
\prod_{t = 1}^N P_{J_t} \cdot s_{2l+k-i} \cdot \prod_{t = N}^{n(i)+1} P_{J_t}^{-1} \cdot p_{l+k, l-1}^{-1} p_{l+k-1, l-1}^{-1} \cdots p_{i+1, l-1}^{-1} p_{i, l}^{-1} p_{i-1, l-1}^{-1} \cdots p_{l, l-1}^{-1} \cdot
\prod_{t = n(i)-1}^{1} P_{J_t}^{-1}.
$$
\end{proof}

\section{$\mathrm{CAT}(\kappa)$ spaces}\label{s5}
The idea of estimating the curvature of a metric space traces back to the works~\cite{Al1},~\cite{Al2}.
They suggested comparing the angle defect of a geodesic triangle in a metric space $X$ with the angle defect of the corresponding triangle in the surface of constant curvature.
These works also provided another construction based on comparing the distance between points on edges of triangles in the original space and in the surface of constant curvature.

The second approach was used in~\cite{Gr} to introduce the notion of $\mathrm{CAT}(\kappa)$ spaces, which we review here.

Let $(X, d)$ be a metric space. 
A path $\gamma \colon [a, b] \to X$ is called \emph{geodesic}
if it is an isometric embedding.
A space $(X, d)$ is called a \emph{geodesic space} if any two points in it can be connected by a geodesic segment.

We denote by $X^2_\kappa$ the complete Riemannian 2-manifold of constant curvature $\kappa$:
\begin{itemize}
\item[$\bullet$] $X^2_0$ is the Euclidean plane $\mathbb{E}^2$;
\item[$\bullet$] $X^2_\kappa$ is the sphere of radius $1/\sqrt{\kappa}$ for $\kappa > 0$;
\item[$\bullet$] $X^2_\kappa$ is the hyperbolic plane $\mathbb{L}^2$ with the metric scaled by $1/\sqrt{-\kappa}$ for $\kappa < 0$.
\end{itemize}

A \emph{triangle} in a geodesic space $X$ is the union $\Delta$ of three geodesic segments called \emph{edges}, that pairwise connect three points called \emph{vertices}.
A \emph{comparison triangle} for $\Delta$ is a triangle $\Delta^*$ in $X^2_\kappa$ with the same lengths of edges.
Such a triangle always exists when $\kappa \le 0$ .
If $\kappa > 0$, for a comparison triangle to exist it is necessary that $l(\Delta) < 2\pi/\sqrt{\kappa}$, where $l(\Delta)$ is the sum of the lengths of edges in $\Delta$.

If $\Delta^*$ is a comparison triangle for $\Delta$, then there is a well-defined isometry from each edge of $\Delta$ to the corresponding edge of $\Delta^*$.
We denote it by $x \mapsto x^*$.

A metric space $(X, d)$ is called a $\mathrm{CAT}(\kappa)$~\emph{space} if the following holds:
\begin{itemize}
\item[(1)] any two points of $X$
(with the distance $< \pi / \sqrt{\kappa}$ for $\kappa > 0$) can be connected by a geodesic segment;
\item[(2)] for any triangle $\Delta$ (with $l(\Delta) < 2\pi / \sqrt{\kappa}$ for $\kappa >0$) and any points $x, y \in \Delta$ we have
\begin{equation}\label{CAT-inequality}
d(x, y) \le d^*(x^*, y^*),
\end{equation}
where $x^*, y^*$ are the corresponding points of the comparison triangle $\Delta^*$, and $d^*$ is the metric of $X^2_\kappa$.
\end{itemize}

The inequality~\eqref{CAT-inequality} is called the $\mathrm{CAT}(\kappa)$ \emph{inequality}.
If~\eqref{CAT-inequality} holds locally in $X$, we say that $X$ has \emph{curvature $\le \kappa$}.

The well-known Cartan--Hadamard theorem implies that a simply connected complete Riemannian manifold of non-positive curvature is contractible.
The same is true for $\mathrm{CAT}(0)$-spaces:

\begin{theorem}[{\cite[Theorems~I.2.6,~I.2.7]{Da}, \cite[\S4]{Gr}}]
Let $X$ be a simply connected complete geodesic space of curvature $\le \kappa \le 0$.
Then $X$ is contractible and is a $\mathrm{CAT}(\kappa)$~space.
\end{theorem}

For non-simply connected spaces, passing to the universal cover gives  the following:

\begin{corollary}\label{NPC-aspherical}
A complete geodesic space of non-positive curvature is aspherical.
\end{corollary}

For some spaces the $\mathrm{CAT}(\kappa)$~inequality can be verified by combinatorial methods.
The work~\cite{Gr} provided a criterion for a cubical complex to be non-positively curved, and in~\cite{Mo} it was generalised to arbitrary polyhedral complexes.

A \emph{polyhedral complex} is a topological space $X$ obtained by attaching convex polytopes via combinatorial equivalences of their faces, so that the images of two different polytopes in $X$ either intersect in a common face or are disjoint.
We also assume that different faces of a single polytope are not identified, so each polytope is homeomorphic to its image in $X$.

Polyhedral complexes are endowed with the \emph{piecewise Euclidean metric}.
For points $x$ and $y$ of a single polytope $P$ the distance is equal to the Euclidean distance in $P \subset \RR^n$, and for points from different polytopes the distance is the infimum of lengths of all piecewise linear paths between $x$ and~$y$.

For each face $F$ of a polytope $P$ define its \emph{link} at $x \in F$ as the set $\link_P F$ of inward-pointing unit vectors at $x$ that are orthogonal to $F$.
It can be checked that the link does not depend on $x \in \relint F$.
If $F$ is a face of a polyhedral complex $X$, then $\link_X F$ is defined as the union of links $\link_P F$ in the polytopes $P \subset X$ containing $F$.

If the polyhedral complex $X$ is \emph{simple}, i.\,e. it consists of simple polytopes, the face decomposition induces the structure of a simplicial complex on $\link_X F$.

The \emph{cubical subdivision} $X_\square$ of a simple polyhedral complex $X$ is obtained by applying the standard cubical subdivision to each face (see~\cite[\S 2.9]{BP}).

Now we recall the results on the curvature of polyhedral complexes.

\begin{theorem}[{the link condition, see \cite[Theorem~I.3.5]{Da} and \cite[\S4.2.A]{Gr}}]\label{link-condition}
A polyhedral complex $X$ with the piecewise Euclidean metric has curvature $\le 0$ if and only if the link of each vertex is $\mathrm{CAT}(1)$.
\end{theorem}

\begin{lemma}[{Gromov's Lemma, see~\cite[\S4.2.E]{Gr} and \cite[Lemma~I.6.1]{Da}}]\label{Gr-lemma}
For a vertex $v$ of a cubical complex $X$ with the piecewise Euclidean metric, $\link_X v$ is $\mathrm{CAT}(1)$ if and only if $\link_X v$ is a flag simplicial complex.
\end{lemma}

For arbitrary polyhedral complex, a criterion for a link to be $\mathrm{CAT}(1)$ is given in terms of metric flagness.
Namely, for a simplicial complex $L$ consider the matrix $A = (a_{ij})$, where $a_{ij}$ is the cosine of the length of the edge between $i$ and~$j$.
A complex $L$ is called \emph{metric flag}, if each set $I$ of pairwise adjacent vertices spans a simplex if and only if the submatrix $A_I$ is positive definite.

\begin{lemma}[{Moussong's Lemma, see~\cite{Mo} and \cite[Lemma~I.7.4]{Da}}]\label{Mo-lemma}
Let $L$ be a piecewise spherical simplicial complex with edge lengths $\ge \pi / 2$.
Then $L$ is $\mathrm{CAT}(1)$ if and only if it is metric flag.
\end{lemma}

\section{Non-positively curved permutohedral complexes}\label{s6}

For permutohedral complexes metric flagness is equivalent to ordinary flagness:

\begin{proposition}\label{link-perm}
Let $v$ be a vertex of $\Perm(\K)$.
Then $\link_{\Perm(\K)} v$ is metric flag if and only if it is flag.
\end{proposition}
\begin{proof}
Fix a vertex $v = (\sigma(1), \ldots, \sigma(m))$. Applying the isometry $x_i \mapsto x_{\sigma^{-1}(i)}$ of $\RR^m$
we can assume $v = (1, 2, \ldots, m)$.
The vertices of $L = \link_{\Perm(\K)} v$ bijectively correspond to the edges containing~$v$.
These edges are of the form $l_i := F(1|2| \cdots| i, i+1| \cdots |m)$.
Since their direction vectors are
$$e_i - e_{i+1} = (0, \ldots, 0, 1, -1, 0, \ldots, 0),$$
then for $|i-j| \ge 2$ the edges $l_i$, $l_j$ are orthogonal,
and for $|i - j| = 1$ the angle between them is $\frac{2\pi}{3}$.
Hence, for $\widehat{L} = \link_{\Perm^{m-1}} v$ the matrix of the length cosines of edges is tridiagonal:
$$
(a_{ij}) = \begin{pmatrix}
1 & -\frac12 & 0 & \dots & 0 & 0 \\
-\frac12 & 1 & -\frac12 & \dots & 0 & 0 \\
0 & -\frac12 & 1 & \dots & 0 & 0 \\
\vdots & \vdots & \vdots & \ddots & \vdots & \vdots\\
0 & 0 & 0 & \dots & 1 & -\frac12\\
0 & 0 & 0 & \dots & -\frac12 & 1
\end{pmatrix}.
$$

For each set $I$ of pairwise adjacent vertices of $L \subset \widehat{L}$, the matrix $A_I$ is also tridiagonal with some $(-\frac12)$-entries replaced by zeroes.
By Sylvester's criterion such a matrix is always positive-definite.

Now suppose that $L = \link_{\Perm(\K)} v$ is metric flag.
Then each set $I$ of pairwise adjacent vertices spans a simplex, since $A_I > 0$.
This means that $\link_{\Perm(\K)} v$ is flag.

By the same reasons the flagness of $L$ implies its metric flagness.
\end{proof}

\begin{lemma}\label{perm-nonpositive}
The following conditions are equivalent:
\begin{itemize}
\item[(a)] the link of each vertex $v \in \Perm(\K)$ is flag;
\item[(b)] the permutohedral complex $\Perm(\K)$ with the piecewise Euclidean metric has curvature $\le 0$;
\item[(c)] the cubical subdivision of $\Perm(\K)$ with the piecewise Euclidean metric has curvature $\le 0$.
\end{itemize}
\end{lemma}
\begin{proof}
The equivalence (a) $\Leftrightarrow$ (b) follows from Theorem~\ref{link-condition}, Moussong's Lemma and Proposition~\ref{link-perm}.

The implication (c) $\Rightarrow$ (a) holds by Theorem~\ref{link-condition} and Gromov's Lemma.

Let us prove (a) $\Rightarrow$ (c).
By Gromov's Lemma we need to check that the link of each vertex in $\Perm(\K)_\square$ is flag.
These vertices are in one-to-one correspondence with the faces of $\Perm(\K)$, and the link of the vertex corresponding to a face $F$ decomposes as
\begin{equation}\label{join-decomp}
\link_{\Perm(\K)_\square} F = \link_{\Perm(\K)} F * \partial F^*.
\end{equation}
To verify the flagness of the first factor we consider a vertex $v \in F$ and use the following equality (see the proof of~\cite[Theorem~I.3.5]{Da}):
$$\link_{\Perm(\K)} F \cong \link_{\link_{\Perm(\K)} v} \sigma_F,
$$
where $\sigma_F$ is the face of $\link_{\Perm(\K)} v$ corresponding to $F \ni v$.
By the assumption $\link_{\Perm(\K)} v$ is flag, so the link of its face $\sigma_F$ (isomorphic to $\link_{\Perm(\K)} F$) is also flag.

Now we prove the flagness of the second factor in~\eqref{join-decomp}. Each face $F \subset \Perm(\K)$ is a polytope
$$
  F(U_1|\cdots | U_p) = \Perm^{|U_1| - 1} \times \cdots \times \Perm^{|U_p| - 1}.
$$
The boundary of the permutohedron is polar dual to the barycentric subdivision of the boundary of the simplex, so the boundary of the polar dual to $F$ is given by
\begin{equation*}
\partial F^* = (\partial \Delta^{|U_1| - 1})' * \cdots * (\partial \Delta^{|U_p| - 1})'.
\end{equation*}
This simplicial complex is always flag, since it is a join of flag simplicial complexes.

Thus, each complex $\link_{\Perm(\K)_\square} F$ is flag, so Gromov's Lemma can be applied to $\Perm(\K)_\square$.
\end{proof}

Henceforth we denote links in permutohedral complexes by $\link v := \link_{\Perm(\K)} v$.
We also use the notation $I+1 := I \cup \{\max I +1 \}$.

The following statement implies that the projection $\rho$ from Section~\ref{s4} preserves the links of vertices.

\begin{lemma}\label{link_1}
The link of the vertex $F(1|2|\cdots|m)$ in $\Perm(\K)$ coincides with $\mathcal{L}(\K)$.
\end{lemma}
\begin{proof}
The edges of $\Perm(\K)$ that contain $v_0 = F(1|2|\cdots|m)$ are
$l_i := F(1|2|\cdots|i-1|i \text{, } i+1| i+2|\cdots|m)$.
We identify these edges with the vertices of $\link v_0$.

Let us show that the set of vertices $\{l_i \colon i \in J \}$ spans a simplex of $\link v_0$ if and only if for each set of consecutive indices $I = \{i, i+1, \ldots, i+k\} \subset J$ we have $I+1 = I \cup \{i + k + 1\} \in \K$.

If $\{l_i \colon i \in J \}$ is a face of the link and $I = \{i, i+1, \ldots, i+k\} \subset J$ is the subset of consecutive elements,
then the permutohedral complex contains the face
$$F(1|2|\cdots|i-1|I+1|i+k+2| \cdots|m),$$
since it is the smallest face of $\Perm(\K)$ that contains all edges $\{l_j \colon j \in I \}$.
Hence, the set $I+1$ is a simplex of $\K$.

Conversely, suppose that for each subset of consecutive indices $I = \{i, i+1, \ldots, i+k\} \subset J$ the set $I+1$ belongs to $\K$.
The set $J$ decomposes as
$$J = J_1 \sqcup \cdots \sqcup J_s = \{j_1, j_1 + 1, \ldots, j_1 + k_1 \} \sqcup \cdots \sqcup \{j_s, j_s + 1, \ldots, j_s + k_s \},$$
where $j_{h+1} > j_h + k_h + 1$.
Then the permutohedral complex contains the face
$$F(1|2|\cdots|J_1 +1| \cdots | J_s+1|\ldots|m),$$
because all subsets $J_h + 1$ are pairwise disjoint simplices of $\K$.
Note that the edges of the face under consideration that contain $v_0$ are precisely $\{l_j \colon j \in J\}$.
\end{proof}

\begin{lemma}
\label{link_v}
The link of the vertex $F(\sigma(1)|\sigma(2)|\cdots|\sigma(m))$ in $\Perm(\K)$ coincides with $\L(\K_{\sigma^{-1}})$, see~\eqref{K_sigma}.
\end{lemma}

\begin{proof}
The permutation of vertices of $\K$ given by $\sigma^{-1} \in S_m$ induces a combinatorial equivalence $\Perm(\K) \to \Perm(\K_{\sigma^{-1}})$.
It maps $F(\sigma(1) |\sigma(2)| \cdots| \sigma(m))$ to $F(1|2|\cdots|m)$.
The statement now follows from Lemma~\ref{link_1}.
\end{proof}

\begin{theorem}\label{perm-NPC}
All links of vertices in $\Perm(\K)$ are flag if and only if 
any two distinct maximal faces of $\K$ have at most one vertex in common.
\end{theorem}
\begin{proof}
We use Lemma~\ref{link_v} and prove the flagness of links by verifying the flagness of $\L(\K_\sigma)$.

We prove the necessity first.
If any two maximal simplices are disjoint then the statement is trivial.
Otherwise, consider a pair of maximal faces $I, J \in \K$, $I \neq J$, with non-empty intersection of the maximal dimension $l-1$.

We permute the vertices of $\K$ so that $I = \{1, 2, \ldots, n+l\}$,
$J = \{n+1, n+2, \ldots, n+l+k \}$.
Then $I \cap J = \{n+1, n+2, \ldots, n+l \}$, and by the maximality
$n \ge 1$, $k \ge 1$.
We claim that $P = \{n, n+1, \ldots, n+l\}$ is a missing face of $\L(\K)$.
Indeed, we have the inclusions $P \subset I \in \K$ and $(P+1) \backslash\{n\} \subset J \in \K$.
Also we have $P+1 \notin \K$, since otherwise the intersection of the faces $I$ and $P+1$ is of dimension $ > (l-1)$, which contradicts the choice of $I$ and $J$.

Hence, the set $P$ is a missing face of $\L(\K)$ by Proposition~\ref{MF_L}. Since $|P| = l+1$ and $\L(\K)$ is flag, we have $l \le 1$.
Thus, maximal faces of $\K$ intersect in at most one vertex.

\smallskip

Now we prove the sufficiency.
According to Lemma~\ref{link_v} for each vertex $v \in \Perm(\K)$
there is a permutation of $\K$ such that $\L(\K_\sigma) = \link v$.
We consider the set $I \subset [m-1]$ of pairwise adjacent vertices of $\L(\K_\sigma)$ and show that $I \in \L(\K_\sigma)$.
After reducing to a set of consecutive vertices we can assume that $I = \{i, i+1, \ldots, i+k\}$.

We prove by induction on $l \le k$ that the set $I_l = \{i, i+1, \ldots, i+l \}$ spans a simplex in $\L(\K_\sigma)$.
The edge $\{i, i+1\}$ belongs to $\L(\K_\sigma)$ by assumption.

Now suppose that $I_l \in \L(\K_\sigma)$, $l < k$.
Let us show that $I_{l+1} = \{i, i+1, \ldots, i+l+1 \}$ also belongs to $\L(\K_\sigma)$.
By the definition of $\L(\K)$ we have $I_{l+1} \in \K_\sigma$, and $\{i+l, i+l+1, i+l+2 \} \in \K_\sigma$ (the edge $\{i+l, i+l+1 \}$ is contained in $\L(\K_\sigma)$ by assumption).
We extend the sets $I_{l+1}$ and $\{i+l, i+l+1, i+l+2 \}$ to the maximal faces $F \in \K_\sigma$ and $G \in \K_\sigma$ respectively.
Then $|F \cap G| \ge |\{i+l, i+l+1\}| = 2$.
The hypothesis on $\K$ implies that the faces $F$ and $G$ coincide, so the set $I_{l+1} + 1 = I_{l+1} \cup \{i+l, i+l+1, i+l+2\}$ is contained in $\K_\sigma$.
This means that $I_{l+1}$ is a simplex of $\L(\K_\sigma)$.
\end{proof}

\begin{proof}[Proof of Theorem~\ref{npc-equiv}]
The theorem follows from Lemma~\ref{perm-nonpositive} and Theorem~\ref{perm-NPC}.
\end{proof}

\begin{proof}[Proof of Theorem~\ref{asphericity}]
The theorem follows from Theorem~\ref{npc-equiv} and Corollary~\ref{NPC-aspherical}.
\end{proof}

\section*{Appendix A.}
The deformations of twins that correspond to the generators~\eqref{all-generators} from Section~\ref{non-K(pi,1)} are shown in
Figures~\ref{24-gens_1},~\ref{24-gens_2},~\ref{24-gens_3},~\ref{24-gens_4}.
Note that these deformations are independent on the configuration of threads 1, 5, 6, so it is sufficient to consider the cases shown.
The deformations shown are admissible because the only forbidden triple intersections in $D_\RR(\K)$ are $\{1, 2, 3\}$,
$\{3, 4, 5\}$, $\{1, 5, 6\}$.

Twins that define loops are enumerated according to the hexagons around which they circulate.

\afterpage{%
\begin{figure}
	\centering
	\includegraphics[width=\linewidth]{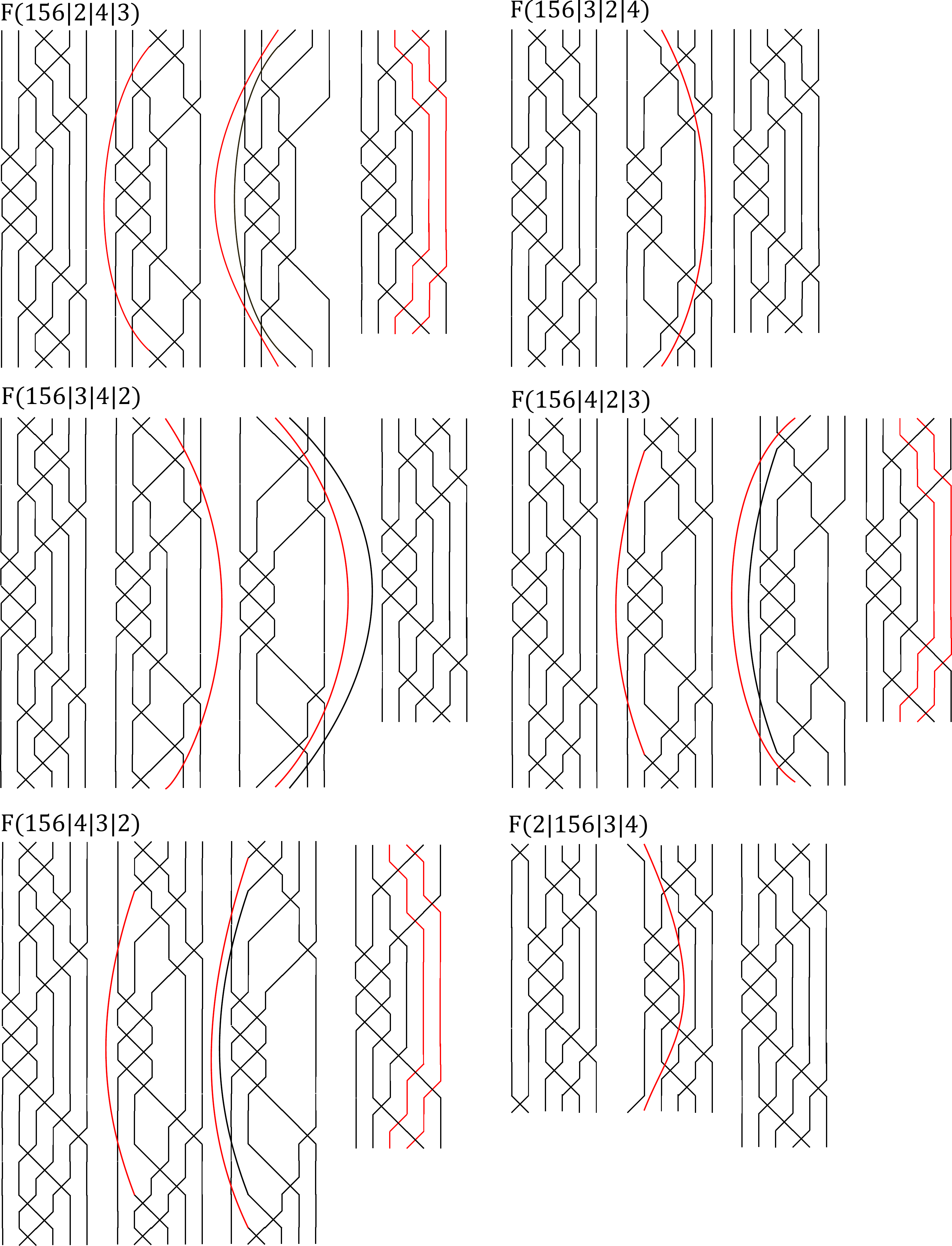}
	\caption{A homotopy of loops of type~III (part 1).}
	\label{24-gens_1}
\end{figure}
\clearpage}
\afterpage{%
\begin{figure}
	\centering
	\includegraphics[width=\linewidth]{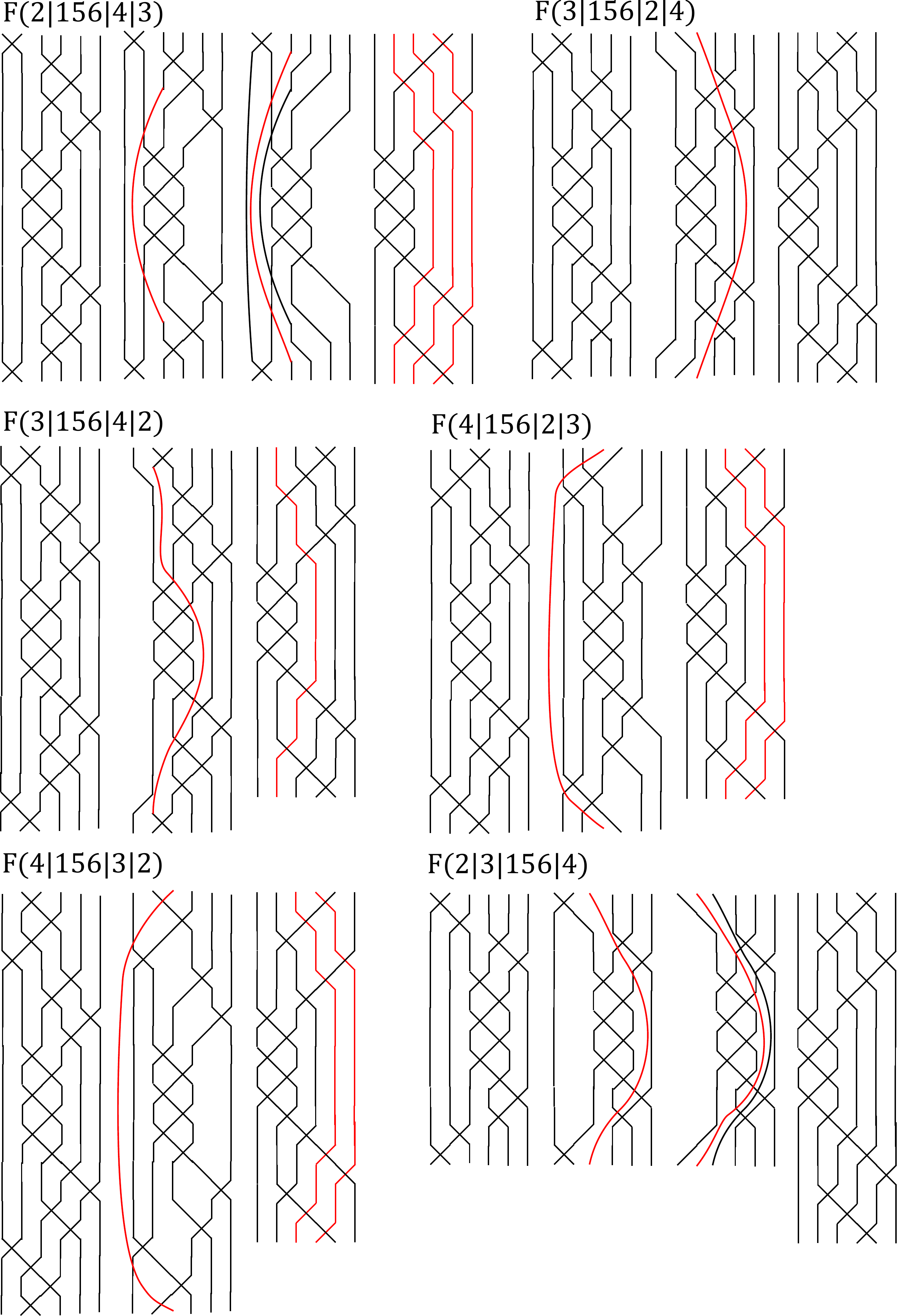}
	\caption{A homotopy of loops of type~III (part 2).}
	\label{24-gens_2}
\end{figure}
\clearpage}
\afterpage{%
\begin{figure}
	\centering
	\includegraphics[width=0.9\linewidth]{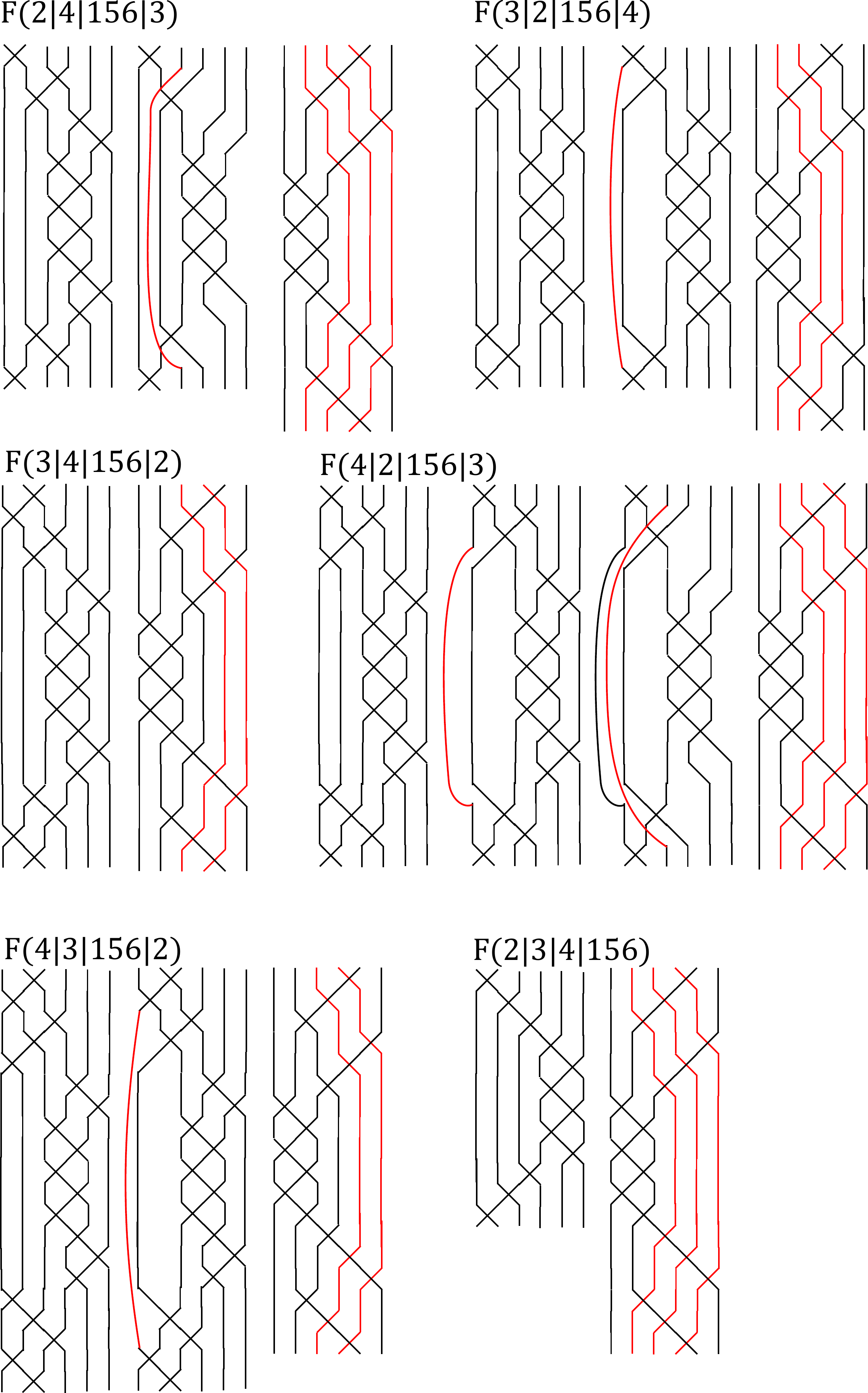}
	\caption{A homotopy of loops of type~III (part 3).}
	\label{24-gens_3}
\end{figure}
\clearpage}
\afterpage{%
\begin{figure}
	\centering
	\includegraphics[width=0.9\linewidth]{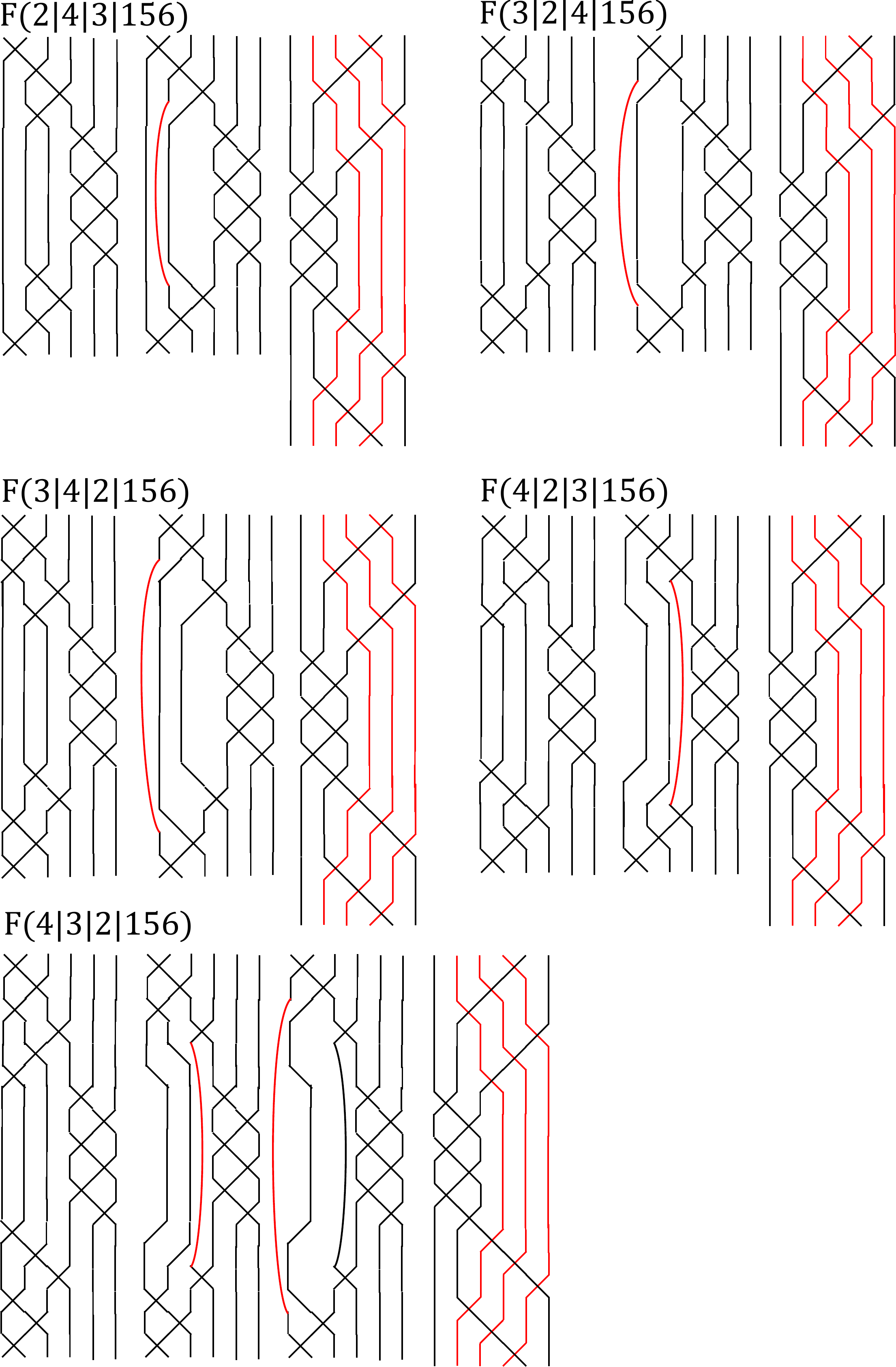}
	\caption{A homotopy of loops of type~III (part 4).}
	\label{24-gens_4}
\end{figure}
\clearpage}

\end{document}